\documentclass[11pt]{article}

\usepackage[none]{hyphenat}
\usepackage[utf8]{inputenc}
\usepackage[T1]{fontenc}
\usepackage{amsfonts}
\usepackage[leqno]{amsmath}
\usepackage{amsthm}
\usepackage[normalem]{ulem}
\usepackage{amssymb}
\usepackage{comment}
\usepackage{float}
\usepackage[dvipsnames]{xcolor}
\usepackage[shortlabels]{enumitem}
\usepackage{mathdots}
\usepackage{todonotes}
\usepackage{geometry}
\usepackage{hyperref}
\usepackage[center]{caption}
\usepackage{marvosym}
\usepackage{latexsym}
\usepackage{tikz}
\usepackage{subfig}
\usepackage{etoolbox}
\usepackage{bbm}
\usepackage{cleveref}
\usepackage{thm-restate}

\makeatletter
\@ifundefined{newcounteralias}{}{
	\renewcommand\thmt@autorefsetup{
		\@xa\def\csname\thmt@envname autorefname\@xa\endcsname\@xa{\thmt@thmname}
	}
}
\makeatother

\hypersetup{
	colorlinks,
	linkcolor=blue,
	urlcolor=black,
	citecolor=blue
}
\setlist[enumerate,itemize]{itemsep=0pt, parsep=0pt}
\apptocmd{\thebibliography}{
	\setlength{\itemsep}{0pt}
	\setlength{\parskip}{0pt}
}{}{}

\newtheorem{theorem}{Theorem}[section]
\newtheorem{lemma}[theorem]{Lemma}
\newtheorem{conjecture}[theorem]{Conjecture}

\def\dd{\hbox{-}}

\newcommand{\mca}{\mathcal}
\newcommand{\poi}{\mathbb N}

\newcommand{\set}[1]{\left\{#1\right\}}
\newcommand{\mt}{\emptyset}

\newcommand{\cov}{\mathrm{cov}}
\newcommand{\fcov}{\mathrm{fcov}}
\newcommand{\OPT}{\mathrm{OPT}}

\newcounter{tbox}
\newcommand{\sta}[1]{\medskip\medskip\refstepcounter{tbox}\noindent{\parbox{\textwidth}{(\thetbox) {\em #1}}}\vspace*{0.3cm}}

\title{Induced Menger Beyond Bounded Degree}

\author{
Maria Chudnovsky\thanks{Princeton University, Princeton, NJ, USA. Supported by NSF Grant DMS-2348219, NSF Grant CCF-2505100, AFOSR grant FA9550-25-1-0275, and a Guggenheim Fellowship.} \and
Julien Codsi\thanks{Princeton University, Princeton, NJ, USA. Supported by NSF Grant DMS-2348219, NSF Grant CCF-2505100, and AFOSR grant FA9550-25-1-0275.}\and
Ajaykrishnan E S\thanks{Department of Computer Science, University of California Santa Barbara, Santa Barbara, CA, USA. Supported by NSF Grant CCF-2505099.}\and
Daniel Lokshtanov\footnotemark[3] \and
Ilya Maier\thanks{Princeton University, Princeton, NJ, USA.}
}

\date{\today}

\begin{document}

\raggedbottom
\maketitle

\begin{abstract}

Menger's theorem states that either there are $q$ vertex-disjoint $A\dd B$ paths in a graph $G$ or there is an $A\dd B$ separator in $G$ of size less than $q$.
An induced version of this theorem asks for a set of $q$ vertex-disjoint and pairwise anticomplete paths or a separator contained in the union of a small number of balls of small radius.
This version of Induced Menger is known to be true in graphs of bounded maximum degree, where the size of the separator depends exponentially on the maximum degree.
In this paper, we strengthen this result in two ways.
First, we show that in graphs of bounded maximum degree and given degeneracy, the dependence on the maximum degree can be made polynomial (with exponential dependence on the degeneracy).

Our second result is the following.
We say that a graph $G$ is {\em $(d,1)$-degree-bounded} if the maximum degree of $G$ is at most $d$.
For $k\ge 2$, a graph $G$ is {\em $(d,k)$-degree-bounded} if there exists a subset $S\subseteq V(G)$ such that the degree of every vertex of $S$ in $G$ is at most $d$ and $G\setminus S$ is $(d,k-1)$-degree-bounded.
We show that in a $(d,k)$-degree-bounded graph, if there do not exist $q$ vertex-disjoint and pairwise anticomplete $A\dd B$ paths, then there is an $A\dd B$ separator contained in the union of balls of radius $k-1$ around a set of size at most $q \cdot (d+1+(k-1)\log n)^{O(d^4)}$.

\end{abstract}

\section{Introduction}
\label{sec:introduction}

The set of all positive integers is denoted by $\poi$ and the set of all positive integers no greater than $k$ is denoted by $[k]$.
Throughout this paper, all logarithms are base $2$.
We use $n$ to denote the number of vertices in a graph.
All graphs in this paper are finite and simple.
For standard graph-theoretic terminology, the reader is referred to \cite{diestel}.

Let $G$ be a graph.
A \textit{path $P$ in} $G$ is an induced subgraph of $G$ that is a path.
For convenience, we treat $P$ and $V(P)$ interchangeably.
For two vertices $u,v\in V(G)$, we say that $u$ is {\em at distance at most $k$} from $v$ if there exists a $u\dd v$ path $P$ in $G$ such that $P$ has at most $k$ edges.
For sets $A,B\subseteq V(G)$, we say that $S\subseteq V(G)$ is an {\em $A\dd B$ separator} if there is no $A\dd B$ path in $G\setminus S$.
We say that $A$ and $B$ are {\em anticomplete} if there are no edges between $A$ and $B$.

For a set $X\subseteq V(G)$, we use $N_G(X)$ to denote the neighborhood of $X$ in $G$.
When the ambient graph $G$ is clear, we simply use $N(X)$.
If $X=\set{x}$, then we write $N(x)$ for $N(\set{x})$.
For $k\in \poi$, we denote the set of all vertices in $V(G)$ at distance at most $k$ from $X$ by $N^k[X]$.
We use $N^0[X]=X$ and $N[X]=N^1[X]$.
$G[X]$ denotes the subgraph of $G$ induced by $X$.

For $d\in \poi$, a graph $G$ is said to be {\em $d$-degenerate} if every nonempty subgraph of $G$ has a vertex of degree at most $d$.

Menger's theorem \cite{menger} is a fundamental result in graph theory:

\begin{theorem}[Menger's theorem \cite{menger}]
\label{mengers_theorem}
	
	Let $G$ be a graph, let $A,B \subseteq V(G)$, and let $k \in \poi$.
	Then either there exist $k$ vertex-disjoint $A \dd B$ paths in $G$, or there exists an $A \dd B$ separator of size at most $k-1$ in $G$.

\end{theorem}

Several generalizations of \Cref{mengers_theorem} were proposed \cite{coarse_menger1,coarse_menger2} in the context of coarse graph theory, but most of them have been disproved \cite{counterexample2, counterexample1}.
However, the following weaker version became popular in the community and remains open:

\begin{conjecture}
\label{InducedMengerConj}

	There exists a function $f$ such that the following holds. Let $q\in \poi$, let $G$ be a graph, and let $A,B \subseteq V(G)$.
	If there do not exist $q$ vertex-disjoint and pairwise anticomplete $A \dd B$ paths in $G$, then there exists $X \subseteq V(G)$ with $|X| \le f(q)$ such that $N[X]$ is an $A \dd B$ separator in $G$.

\end{conjecture}

Conjecture \ref{InducedMengerConj} is sometimes called the Induced Menger Conjecture. A version where $f(q)=q$ was proposed by Hickingbotham and Joret \cite{conjecture} and later disproved by \cite[Lemma 5]{coarse_menger1}. Conjecture \ref{InducedMengerConj} is known to hold in graphs with bounded maximum degree. 
Indeed, Gartland, Korhonen, and Lokshtanov \cite{induced_menger1} and, independently, Hendrey, Norin, Steiner, and Turcotte \cite{induced_menger2} proved that either a graph $G$ has $q$ anticomplete $A\dd B$ paths or $G$ admits an $A\dd B$ separator whose size has an exponential dependence on the maximum degree $\Delta$ of $G$.
Note that in this case, one can immediately bound the size of the separator.

\begin{theorem}[\cite{induced_menger1, induced_menger2}]
\label{ind_menger_max_degree}

	Let $\Delta, q \in \poi$, let $G$ be a graph with maximum degree at most $\Delta$, and let $A,B\subseteq V(G)$.
	If there do not exist $q$ vertex-disjoint and pairwise anticomplete $A\dd B$ paths in $G$, then there is an $A\dd B$ separator $S$ of size at most $q(\Delta +1)^{\Delta^2+1}$.
	
\end{theorem}

Our first result improves the separator size to have a polynomial dependence on the maximum degree in $d$-degenerate graphs.

\begin{restatable}{theorem}{Degeneracy}
\label{ind_menger_bdd_degeneracy}

	Let $d, \Delta, q \in \poi$, let $G$ be a $d$-degenerate graph with maximum degree at most $\Delta$, and let $A,B\subseteq V(G)$.
	If there do not exist $q$ vertex-disjoint and pairwise anticomplete $A\dd B$ paths in $G$, then there is an $A\dd B$ separator $S$ of size at most $q\cdot (\Delta+1)^{f(d)} \cdot g(d)$, where $f(d)=d(d+1)$ and $g(d)=(2f(d)+1)^{4f(d)^2+1}$.
	
\end{restatable}

Next, for all $d, k \in \poi$ we define the class of {\em $(d,k)$-degree-bounded} graphs as follows.
A graph $G$ is {\em $(d,1)$-\allowbreak degree-\allowbreak bounded} if the maximum degree of $G$ is at most $d$.
For $k\ge 2$, a graph $G$ is {\em $(d,k)$-degree-bounded} if there exists a subset $S\subseteq V(G)$ such that the degree of every vertex of $S$ in $G$ is at most $d$ and $G\setminus S$ is $(d,k-1)$-degree-bounded.
Our second result proves a version of Conjecture \ref{InducedMengerConj} for $(d,k)$-degree-bounded graphs; however, we allow the size of the set $X$ to grow polylogarithmically in the number of vertices of $G$ and the radius to be $k-1$.

\begin{restatable}{theorem}{InducedMenger}
\label{ind_menger}

	Let $d,k,q \in \poi$, let $G$ be a $(d,k)$-degree-bounded graph, and let $A,B\subseteq V(G)$.
	If there do not exist $q$ vertex-disjoint and pairwise anticomplete $A\dd B$ paths in $G$, then there exists $X\subseteq V(G)$ such that $N^{k-1}[X]$ is an $A\dd B$ separator and $|X|\le 96kq \cdot (d+1+18(k-1)\log (2n))^{f(d)} \cdot g(d)$, where $f(d)=d(d+1)+2$ and $g(d)=(2f(d))^{4f(d)^2}$.

\end{restatable}

Finally, we prove a consequence of \Cref{ind_menger} that only requires degeneracy.

\begin{restatable}{theorem}{IndMengDen}
\label{ind_menger_degenerate}

	Let $d, q \in \poi$, let $G$ be a $d$-degenerate graph, and let $A,B\subseteq V(G)$.
	If there do not exist $q$ vertex-disjoint and pairwise anticomplete $A\dd B$ paths in $G$, then there exists $X\subseteq V(G)$ such that $N^{\lfloor \log(2n) \rfloor}[X]$ is an $A\dd B$ separator and $|X|\le 96q \cdot (4d+1+18\log (2n))^{f(d)} \cdot g(d)$, where $f(d)=32d(d+1)+4$ and $g(d)=(2f(d))^{4f(d)^2}$.

\end{restatable}

\subsection{Outline of the paper}

In \Cref{sec:ind_menger_bdd_degree}, we prove \Cref{ind_menger_bdd_degeneracy}.
In \Cref{sec:proof_of_main_thm}, we introduce a linear program to compute a fractional $A\dd B$ separator and use it to prove \Cref{ind_menger}.
Finally, in \Cref{sec:ind_menger_degenerate} we prove that every $d$-degenerate graph is $(4d, \lfloor \log(2n) \rfloor)$-degree-bounded, and deduce \Cref{ind_menger_degenerate} from \Cref{ind_menger}.

\section{Bounded Degree Graphs}
\label{sec:ind_menger_bdd_degree}

In this section, we prove \Cref{ind_menger_bdd_degeneracy}.
This version of the induced Menger theorem for graphs with bounded maximum degree is a key ingredient for our arguments beyond the bounded degree case.

\Degeneracy*

We will need the following definition from \cite{subpoly-tw}.
Given a graph $G$ and a positive integer $s$, an {\em $s$-size edge partition} is defined to be a partition $\Lambda = (\Lambda_1,\dots, \Lambda_{\ell})$ of the edge set of $G$ such that every connected component of the graph $(V(G), \Lambda_i)$ has at most $s$ vertices.
We say that $\Lambda$ is a {\em star partition} if for every $i\in [\ell]$, every component of $(V(G), \Lambda_i)$ is either a single vertex or is isomorphic to $K_{1,t}$ for some $t\in \poi$.

We start with a lemma, which is a slight modification of Theorem 2.1 in \cite{tw19}.

\begin{lemma}
\label{star_partition_from_degeneracy}

Let $d \in \poi$ and let 
	$G$ be a $d$-degenerate graph.
	Then $E(G)$ admits a star partition with at most $d(d+1)$ parts.
	
\end{lemma}

\begin{proof}
	
	Since $G$ is $d$-degenerate, it follows that $G$ is $(d+1)$-colorable.
	We fix such a coloring and let $S_1,\dots,S_{d+1}$ be the color classes.
	Let $v_1,\dots,v_n$ be a degenerate ordering of $V(G)$, which is an ordering such that $|N(v_j)\cap \set{v_{j+1},\dots,v_n}|\le d$ for every $j\in[n]$.
	For every $j\in [n]$, let $E_j$ be the set of edges between $v_j$ and $N(v_j)\cap \set{v_{j+1},\dots,v_n}$.
	It follows that $|E_j|\le d$.
	Let $c: E(G)\to [d]$ be a (non-proper) coloring of the edges of $G$ such that for every $j\in [n]$, the edges of $E_j$ are of distinct colors.
	
	For $i\in[d+1]$ and $k\in [d]$, define $\Lambda_i^k=\set{e\in E(G) \mid c(e)=k \text{ and } e\in E_j \text{ where } v_j\in S_i}$.
	Then $\Lambda=(\Lambda_1^1,\dots,\Lambda_{d+1}^d)$ is an edge partition of $E(G)$ with at most $d(d+1)$ parts.
	Note that in the graph $G_i^k=(V(G),\Lambda_i^k)$, every vertex of $S_i$ has at most one neighbor and every edge of $G_i^k$ is incident with a vertex in $S_i$.
	Thus $\Lambda$ is a star partition as required.
	This completes the proof.
		
\end{proof}

We will also need the following, which is immediate from Lemma 12.6 in \cite{subpoly-tw}.

\begin{lemma}[Chudnovsky, Codsi, E S, Lokshtanov \cite{subpoly-tw}]
\label{ind_menger_from_edge_partition}
	
	Let $G$ be a graph with an $s$-size edge partition $\Lambda$ with $\ell$ parts, for positive integers $\ell,s$.
	Let $q$ be a positive integer and let $A,B \subseteq V(G)$.
	Then $G$ either has a collection of $q$ vertex-disjoint and pairwise anticomplete $A\dd B$ paths, or has an $A \dd B$ separator of size at most $q \cdot f(\ell,s)$, where $f(\ell,s) = s^{\ell} \cdot (2\ell+1)^{4\ell^2+1}$.

\end{lemma}

We are now ready to prove \Cref{ind_menger_bdd_degeneracy}.

\begin{proof}[Proof of \Cref{ind_menger_bdd_degeneracy}]
	
	By \Cref{star_partition_from_degeneracy}, $G$ admits a star partition $\Lambda$ with at most $\ell = d(d+1)$ parts.
	Since the maximum degree in $G$ is at most $\Delta$, $\Lambda$ is a $(\Delta+1)$-size edge partition with at most $\ell$ parts.
	The claim follows by \Cref{ind_menger_from_edge_partition}.
	
\end{proof}

\section{Proof of \Cref{ind_menger}}
\label{sec:proof_of_main_thm}

In this section, we prove \Cref{ind_menger} using LP~\ref{lp} to compute a fractional $A\dd B$ separator.
We will need some definitions from \cite{subpoly-tw}, which we restate here.

Let $G$ be a graph, $X\subseteq V(G)$, and let $\mca F$ be a family of subsets of $V(G)$.
A {\em fractional cover} of $X$ using $\mca F$ is an assignment $\{x_F\}_{F \in \mca F}$ of non-negative real numbers to elements of $\mca F$ such that $\sum_{\substack{F \in \mca F \\ v \in F}} x_F \ge 1$ for every $v \in X$.
The \emph{fractional cover number} of $X$ with respect to $\mca F$, denoted $\fcov_{\mca F}(X)$, is the minimum of $\sum_{F\in\mca F}x_F$ over all fractional covers $\{x_F\}_{F \in \mca F}$ of $X$.
A subset $\mca F'$ of $\mca F$ is a \emph{cover} of $X$ using $\mca F$ if every vertex of $X$ is contained in at least one element of $\mca F'$.
The \emph{cover number} of $X$ using $\mca F$, denoted by $\cov_{\mca F}(X)$, is the size of the smallest subfamily $\mca F'$ of $\mca F$ such that every vertex of $X$ is contained in some element of $\mca F'$. 

Let $\Pi = (L_1,\dots,L_k)$ be an ordered partition of $V(G)$.
For convenience, for every $i\in [k]$, let $L_{\le i}=\bigcup_{j\le i} L_j$.
We define $L_{<i},L_{\ge i}$, and $L_{>i}$ analogously.

We define the \emph{layer graph} $\vec{G}$ of $(G,\Pi)$ as the directed graph with $V(\vec{G}) = V(G)$ and $(u,v) \in E(\vec{G})$ if and only if $\set{u,v} \in E(G)$ and $u \in L_i$, $v \in L_j$ for some $i<j$.
For vertices $u,v \in V(G)$, we say that $v$ is a \emph{descendant} of $u$, and $u$ is an \emph{ancestor} of $v$, if there exists a directed path from $u$ to $v$ in $\vec{G}$.
Note that a vertex $u$ is always an ancestor of itself.
Similarly, $v$ is a \emph{child} of $u$, and $u$ is a \emph{parent} of $v$, if $(u,v)$ is an arc of $\vec{G}$.

The \emph{layered family} $\mca F$ corresponding to $(G,\Pi)$ is defined as 
\[\set{\set{v\in V(G) \mid \text{$v$ is a descendant of $u$}} \mid \text{ $u\in V(G)$ has no parent}}.\]
The vertex $u$ used to define such a set $F$ is called the \emph{center} of $F$.
It follows from the definition that $\mca F$ covers $V(G)$ and that the center of every set in $\mca F$ is unique to that set.

A family $\mca F$ of vertex subsets of $G$ is called a \emph{layered family} of $G$ if there exists an ordered partition $\Pi$ of $V(G)$ such that $\mca F$ is the layered family corresponding to $(G,\Pi)$.
If $k$ is the smallest positive integer such that every $F\in\mca F$ intersects at most $k$ parts of $\Pi$, then we say that $\mca F$ has \emph{thickness} $k$.

It follows immediately from the definition of $(d,k)$-degree-boundedness that every $(d,k)$-degree-\allowbreak bounded graph $G$ admits a vertex partition $(L_1,\dots,L_k)$ such that for every $i\in [k]$ and every vertex $v\in L_i$ we have that $|N(v)\cap L_{\le i}|\le d$.
We call such a partition and the layered family associated with it {\em $d$-degenerate}.

Let $G$ be a $(d,k)$-degree-bounded graph with a $d$-degenerate layered family $\mca F$.
Let $A,B \subseteq V(G)$, and let $\mca P_{A,B}$ be the set of all
$A\dd B$ paths in $G$.
Consider the following LP.

\begin{align}
\label{lp}
	\text{Minimize :} &\sum_{F\in \mca F} x_F\\
	\nonumber \text{Subject To :} &\sum_{\substack{F \in \mca F \\ F \cap P \neq \mt}} x_F \ge 1 && \forall P \in \mca P_{A,B}\\
	\nonumber & x_F \ge 0 &&\forall F \in \mca F
\end{align}

We now outline the proof of \Cref{ind_menger}.
Consider the optimum value $\OPT$ of LP~\ref{lp}.
If $\OPT$ is small, then we can get an $A\dd B$ separator using \Cref{lp_rounding}, stated shortly.
If $\OPT$ is large, we will use \Cref{ab_path_packing} to obtain an induced subgraph of $G$ with maximum degree at most $O(d+k\cdot \log n)$ in which there exist many $A\dd B$ paths.
We then obtain a contradiction using \Cref{ind_menger_bdd_degeneracy}.

We start with two results from \cite{subpoly-tw}.

\begin{theorem}[Chudnovsky, Codsi, E S, Lokshtanov \cite{subpoly-tw}]
\label{lp_rounding}

	Let $G$ be a graph, $k\in \poi$, and $\mca F$ be a layered family of $G$ with thickness at most $k$.
	Let $A,B \subseteq V(G)$ be vertex subsets of $G$ and suppose $\set{x_F}_{F\in \mca F}$ is an optimal solution to LP~\ref{lp} corresponding to $(G,\mca F, A, B)$.
	Then, there exists an $A\dd B$ separator $S$ in $G$ such that
	\[\fcov_{\mca F}(S)\le 8k\log(2n)\cdot \sum_{F\in \mca F} x_F.\]
	
\end{theorem}

\begin{theorem}[Chudnovsky, Codsi, E S, Lokshtanov \cite{subpoly-tw}]
\label{ab_path_packing}

	Let $G$ be a graph, $k\in \poi$, and $\mca F$ be a layered family of $G$ with thickness at most $k$.
	Let $A,B \subseteq V(G)$ be vertex subsets of $G$.
	Then, for every $\ell \ge \frac{1}{6}\log(4|\mca F|)$, there exists a multiset $\mca Q$ of induced $A\dd B$ paths in $G$ with $| \mca Q| \ge \ell \cdot \OPT$, where $\OPT$ denotes the optimum value of LP~\ref{lp} corresponding to $(G,\mca F,A,B)$, such that for every $F \in \mca F$,
	\begin{itemize}
		\item the number of paths in $\mca Q$ that intersect $F$ is at most $6(\ell+1)$, and
		\item every path in $\mca Q$ intersects $F$ at most $2k-1$ times.
	\end{itemize}

\end{theorem}

We will also need the following theorem.

\begin{theorem}[Chv\'{a}tal \cite{chvatal1979greedy}]
\label{fcov_to_cov}

	Let $U$ be a set and let $\mca F$ be a family of subsets of $U$.
	If $S\subseteq U$ satisfies $\fcov_{\mca F}(S) \le k$, then it holds that $\cov_{\mca F}(S) \le k\cdot \log(2|U|)$.

\end{theorem}

We are now ready to prove \Cref{ind_menger}, which we restate for convenience.

\InducedMenger*

\begin{proof}

	For $k=1$, $G$ has maximum degree at most $d$ and the claim follows by \Cref{ind_menger_bdd_degeneracy}.

	Thus, assume that $k\ge 2$ and that there do not exist $q$ pairwise vertex-disjoint and anticomplete $A \dd B$ paths in $G$.
	Let $\Pi = (L_1,\dots,L_k)$ be a $d$-degenerate vertex partition of $G$, and let $\mca F$ be the $d$-degenerate layered family of $(G,\Pi)$.
	Let $\OPT$ be the optimum value of LP~\ref{lp}, and define
	\begin{align*}
		\ell &= \left\lceil \frac{1}{6}\log(4|\mca F|)\right\rceil \\
		\Delta &= d+18(k-1)\log(2n) \\
		T &= q \cdot (\Delta+1)^{f(d)-2} \cdot g(d)
	\end{align*}
	
	Suppose that $\OPT \le 12 T$.
	Then by \Cref{lp_rounding} there exists an $A\dd B$ separator $S$ in $G$ with $\fcov_{\mca F}(S)\le 8k\log(2n)\cdot \OPT$.
	By \Cref{fcov_to_cov}, $\cov_{\mca F}(S)\le 8k\log^2(2n)\cdot \OPT$.
	Let $\mca F'$ be the cover of $S$ with $|\mca F'| \le 8k\log^2(2n)\cdot \OPT$.
	Let $X$ be the set of centers of the elements of $\mca F'$ and observe that $\cup_{F\in \mca F'} F\subseteq N^{k-1}[X]$ as required.
	
	Thus, we may assume that $\OPT > 12T$.
	By \Cref{ab_path_packing}, there exists a multiset $\mca Q$ of induced $A\dd B$ paths in $G$ with $ |\mca Q| \ge \ell \cdot \OPT$, such that for every $F \in \mca F$,
	\begin{itemize}
		\item the number of paths in $\mca Q$ that intersect $F$ is at most $6(\ell+1)$, and
		\item every path in $\mca Q$ intersects $F$ at most $2k-1$ times.
	\end{itemize}
	Let $U=\cup_{Q\in \mca Q} Q$ and let $G'=G[U]$.
	We claim that:
	
	\sta{There exist more than $T$ vertex-disjoint $A\dd B$ paths in $G'$. \label{vtx_disjoint_paths}}
	
	Suppose that there exist at most $T$ vertex-disjoint $A \dd B$ paths in $G'$.
	By \Cref{mengers_theorem}, there is an $A \dd B$ separator $S$ in $G'$ with $|S| \le T$.
	Since every $F \in \mca{F}$ intersects at most $6(\ell+1)$ elements of $\mca Q$, it follows that the number of elements of $\mca Q$ that meet $S$ is at most
		\[6 (\ell+1) T < 6 (\ell+1) \frac{\OPT}{12} \le \ell \cdot \OPT \le |\mca Q|,\]
		contrary to the fact that $S$ is an $A \dd B$ separator.
	This proves \eqref{vtx_disjoint_paths}.\\
	
	Next, we show that:
	
	\sta{$G'$ has maximum degree at most $\Delta$. \label{max_degree_bound}}
	
	For every $i\in[k]$ and every $v\in L_i\cap U$, there exists $F\in \mca F$ such that $N_{G'}(v)\cap L_{>i}\subseteq F$.
	Since at most $6(\ell + 1)$ paths of $\mca Q$ meet $F$, and each of those paths meets $F$ at most $2k-1$ times, it follows that $|N_{G'}(v)\cap F|\le 6(\ell+1)(2k-1)$.
	Since $v$ has degree at most $d$ in $G[L_{\le i}]$, we have that $v$ has degree at most $d + 6(\ell+1)(2k-1) \le \Delta$ in $G'$.
	This proves \eqref{max_degree_bound}.\\
	
	Since $G'$ is an induced subgraph of $G$, $G'$ is $d$-degenerate, and there do not exist $q$ pairwise disjoint and anticomplete $A \dd B$ paths in $G'$.
	Consequently, by \eqref{max_degree_bound} and \Cref{ind_menger_bdd_degeneracy}, $G'$ admits an $A \dd B$ separator of size at most $q\cdot (\Delta+1)^{f(d)-2} \cdot g(d)$.
	Now by \Cref{mengers_theorem} there do not exist more than $q\cdot (\Delta+1)^{f(d)-2} \cdot g(d) = T$ pairwise vertex-disjoint $A \dd B$ paths in $G'$, contrary to \eqref{vtx_disjoint_paths}.
	This completes the proof.
	
\end{proof}

\section{Proof of \Cref{ind_menger_degenerate}}
\label{sec:ind_menger_degenerate}

To prove \Cref{ind_menger_degenerate}, we first show that every $d$-degenerate graph is $(4d, \lfloor \log(2n) \rfloor)$-degree-\allowbreak bounded.

\begin{theorem}
\label{degenerate_partition}
	
	Let $d \in \poi$, and let $G$ be a $d$-degenerate $n$-vertex graph.
	Then there exists a partition $(L_1, \dots, L_k)$ of $V(G)$ with the following properties:
	\begin{enumerate}
		\item $k \le \lfloor \log(2n) \rfloor$.
		\item For every $i \in [k]$ and $v \in L_i$, we have $\deg_{G[L_{\le i}]}(v) \le 4d$.
	\end{enumerate}

\end{theorem}

\begin{proof}

	The proof is by induction on $n$.
	For $n\le 2$, $L_1=V(G)$ is a valid partition.
	
	Thus, assume $n\ge3$.
	Since $G$ is $d$-degenerate, it follows that $|E(G)|\le dn$.
	Hence, the average degree in $G$ is at most $2d$, and so there exists a set $L_k\subseteq V(G)$ of size at least $n/2$ such that for every $v\in L_k$ we have $\deg_G(v)\le 4d$.
	By induction, let $(L_1,\dots,L_{k-1})$ be a partition of $V(G)\setminus L_k$ such that for every $i \in [k-1]$ and $v \in L_i$, we have $\deg_{G[L_{\le i}]}(v) \le 4d$.
	It follows that $(L_1,\dots,L_k)$ satisfies the requirements of the claim.
	This completes the proof.

\end{proof}

We can now prove \Cref{ind_menger_degenerate}, which we restate.

\IndMengDen*

\begin{proof}

	Let $d \in \poi$ and let $G$ be a $d$-degenerate graph.
	By \Cref{degenerate_partition}, $G$ is $(4d, \lfloor \log(2n) \rfloor)$-degree-\allowbreak bounded.
	Now the assertion of \Cref{ind_menger_degenerate} follows from \Cref{ind_menger}.

\end{proof}

\section{AI Disclosure}

We used GPT-6.3 Astra to proofread the manuscript.
No AI tools were used to create the proof.

\bibliographystyle{plain}
\bibliography{ref}

\end{document}